\documentclass[10pt,conference]{ieeeconf}
\IEEEoverridecommandlockouts

\usepackage{amsmath,amssymb,amsfonts}
\usepackage{graphicx}
\usepackage{cite}
\usepackage{bm}
\usepackage{algorithm}
\usepackage{xcolor}
\usepackage{tikz}
\usetikzlibrary{positioning,arrows.meta,fit}
\usepackage{booktabs,tabularx,array}
\usepackage[protrusion=false]{microtype}
\newtheorem{theorem}{Theorem}
\newtheorem{lemma}{Lemma}

\newtheorem{definition}{Definition}
\newtheorem{assumption}{Assumption}
\newtheorem{remark}{Remark}

\providecommand{\TT}{\mathbb{T}}
\providecommand{\RR}{\mathbb{R}}
\providecommand{\Prob}{\mathsf{P}}
\providecommand{\wrap}[1]{\left[#1\right]}
\providecommand{\E}{\mathsf{E}}
\newcommand{\dd}{\mathrm{d}}

\newcommand{\PX}{P_X}
\newcommand{\PY}{P_Y}
\newcommand{\PXY}{P_{XY}}
\newcommand{\Pc}[1]{P_{X\mid Y}(\cdot\mid #1)}
\newcommand{\cF}{\mathcal{F}}

\begin{document}

\title{A Nonlinear Filtering Model of Cross-Frequency Coupling (CFC)}

\author{
    Jiangjun Yu$^{1,2}$, 
    Amirhossein Taghvaei$^{5}$,
    Howard Gritton$^{3,4}$,
    and Prashant G. Mehta$^{1,2}$ %
    \thanks{This work is supported by the NSF award 2515342.}
    \thanks{
    $^1$Coordinated Science Laboratory, 
    $^2$Department of Mechanical Science and Engineering, 
    $^3$Department of Comparative Biosciences, 
    $^4$Department of Bioengineering at the University of Illinois Urbana-Champaign, and 
    $^5$Department of Aeronautics and Astronautics at the University of Washington.
    Corresponding e-mail: jy48@illinois.edu}
}

\maketitle

\begin{abstract}
    Cross-frequency coupling (CFC) refers to interactions between neural oscillations at different frequencies. Extensive electrophysiological evidence of CFC has been reported in neural activity. A prominent example of CFC is phase-amplitude coupling (PAC), in which the phase of a low-frequency oscillation modulates the amplitude of a high-frequency oscillation. In this paper, a novel model of PAC is proposed. The latent (hidden) process comprises the phases of $n$ oscillators arranged in a nested hierarchy, observed through a nonlinear noisy function. An optimal-transport-based nonlinear filtering algorithm takes noisy observations as input and produces the posterior distribution of the hidden state as output. The posterior distribution is related to PAC in neural rhythms. We illustrate the overall approach using a numerical example with three nested phases.
\end{abstract}

\section{Introduction}
Neural oscillations, rhythmic patterns of neural activity recorded as local field potentials (LFP), electroencephalography (EEG) and magnetoencephalography (MEG), are conserved across species and span frequency bands from delta (1--4 Hz) to gamma (60--100 Hz)~\cite{buzsaki2013scaling,buzsaki2023brain}. Their functional role remains a central open question in neuroscience~\cite{kopell2014beyond}. Rhythms in different bands do not evolve in isolation: they interact through \emph{cross-frequency coupling} (CFC) ~\cite{jensen2007cross,canolty2010functional}. The most widely reported form is \emph{phase-amplitude coupling} (PAC), in which the phase of a slower oscillation modulates the amplitude of a faster oscillation. In human neocortex, high-gamma power is phase-locked to the theta rhythm~\cite{canolty2006high}; in rat prefrontal cortex, theta-gamma coupling emerges at cue detection, driven by phasic acetylcholine release~\cite{howe2017acetylcholine}; and in primary auditory cortex, delta phase modulates theta amplitude while theta phase modulates gamma amplitude~\cite{lakatos2005oscillatory}. The last finding is a nested hierarchy of three rhythms, each modulated by the next slower one. In speech processing, the delta, theta and gamma bands match the time scales of phrases, syllables and phonemes, and nested rhythms have been proposed as a mechanism for parsing continuous speech into these units~\cite{giraud2012cortical,gross2013speech,hyafil2015speech}.

In the existing literature, PAC is commonly quantified by a signal-processing approach: the recording is band-pass filtered into two bands of interest, then the slow phase and fast amplitude are extracted using the Hilbert transform. The coupling strength is then measured by the modulation index~\cite{tort2010measuring}. The pipeline is sensitive to the choice of bands and filters, and is prone to spurious coupling~\cite{kramer2008sharp,aru2015untangling}. Model-based alternatives represent each rhythm as a latent oscillator in a state-space model and estimate its phase and amplitude by Kalman filtering~\cite{matsuda2017time,soulat2022state}. In these models, however, the coupling is estimated after the fact from the filtered components, instead of being part of the generative model.

In this paper, PAC is modeled as a property of the observation process. The hidden state is the vector of phases of $n$ independent oscillators; the observation is generated by a nested hierarchy in which each oscillator sets the amplitude of the next faster one, and only the fastest layer is measured in noise, generalizing the delta-theta-gamma hierarchy of~\cite{lakatos2005oscillatory}. Inferring PAC then becomes a nonlinear filtering problem: computing the posterior distribution of the phases given the observation history. The posterior is typically multimodal, as a sinusoidal carrier does not distinguish a phase from its mirror image, and the slow phases enter only through amplitudes, making Gaussian approximations possibly inadequate.

For such problems, we adopt the viewpoint of controlled interacting particle systems~\cite{taghvaei2021optimal}: the posterior is represented by a population of $N$ particles, and each observation is assimilated by \emph{transporting} the particles rather than reweighting them, as in importance-sampling particle filters~\cite{Gordon1993}, which avoids weight degeneracy~\cite{snyder2008obstacles}. Any such update is a transport map from the prior to the posterior~\cite{elmoselhy2012bayesian,reich2013nonparametric,spantini2022coupling}, and two forms of the map are considered. In the feedback particle filter (FPF)~\cite{yang2013feedback}, the map is given by a gain function obtained from a Poisson equation; its constant-gain approximation is the ensemble Kalman filter (EnKF)~\cite{Evensen2003}. An FPF on the torus, in which a population of oscillators encodes the posterior of hidden phases, was introduced in~\cite{tilton2013multi} for weakly coupled oscillators; here the phases are independent and the coupling resides in the observation model. In the optimal transport (OT) approach~\cite{taghvaei2022optimal,aljarrah2024nonlinear}, the map is the optimal one for a quadratic cost, characterized by a max-min problem that involves only simulated samples of the state and the observation, so that the likelihood is never evaluated and the map may be represented by a neural network. The max-min formulation was extended to Riemannian manifolds in~\cite{grange2023computational}.

The contributions of this paper are as follows. (i) A hierarchical hidden-phase model of PAC is proposed in which the coupling is structural, and its inference is posed as a nonlinear filtering problem. (ii) The OT formulation of the filter update is established on the torus: the max-min problem admits a solution, the resulting map is unique, pushes the prior to the posterior, and is a gradient displacement with respect to the flat metric (Theorem~\ref{thm:otupdate}), using McCann's theorem~\cite{mccann2001polar} in place of Brenier's. (iii) Two particle algorithms on the torus are described, the EnKF and the OT particle filter with a periodic network parametrization of the map, and they are compared, together with the extended Kalman filter (EKF)~\cite{Jazwinski1970}, on a three-layer model. The posterior produced by the filter is then used to recover the PAC of the model.

The rest of the paper is organized as follows. Section~\ref{sec:problem} states the model and the filtering problem in continuous time. Section~\ref{sec:theory} introduces the particle representation of the posterior and the conditional transport map, in its FPF and OT forms, and states the main result. Section~\ref{sec:algorithms} describes the two algorithms. Numerical results are presented in Section~\ref{sec:numerical}, and Section~\ref{sec:conclusion} concludes the paper. Proofs are in the Appendix.

\section{Problem Formulation}\label{sec:problem}
\subsection{Notation}
Let $\TT$ denote the unit circle, identified with $[0, 2\pi)$ with the endpoints glued, and $\TT^n$ the $n$-torus. A \emph{lift} of $\theta\in\TT^n$ is any $x\in\RR^n$ with $x\bmod2\pi=\theta$, and a function on $\TT^n$ is identified with its $2\pi$-periodic lift to $\RR^n$. $\mathcal{P}(\TT^n)$ is the set of Borel probability measures on $\TT^n$. For a measurable map $T: \TT^n \to \TT^n$, the pushforward of a measure $\mu \in \mathcal{P}(\TT^n)$ by $T$ is defined as $T_\#\mu(A) = \mu(T^{-1}(A))$ for any Borel set $A \subseteq \TT^n$.

\subsection{Hidden phases}
The hidden state is the vector of phases $\theta_t = (\theta^1_t, \theta^2_t, \allowbreak \dots, \theta^n_t) \in \TT^n$, where each $\theta^\ell$ represents the phase of the $\ell$-th oscillator with natural frequency $\omega^\ell$. We assume that the natural frequencies are ordered as $0 < \omega^1 < \omega^2 < \dots < \omega^n$. Each phase evolves according to:
\begin{equation}\label{eq:dynamics}
    \mathrm{d}\theta_t^\ell = \omega^\ell\,\mathrm{d}t + \sigma_B\,\mathrm{d}B_t^\ell \mod 2\pi,\qquad \ell=1,\ldots,n,
\end{equation}
with $\theta_0\sim\pi_0\in\mathcal{P}(\TT^n)$, where $B_t=(B_t^1,\ldots,B_t^n)$ is a standard Wiener process and $\sigma_B \geq 0$ is the noise intensity. 

\subsection{Hierarchical observation model}
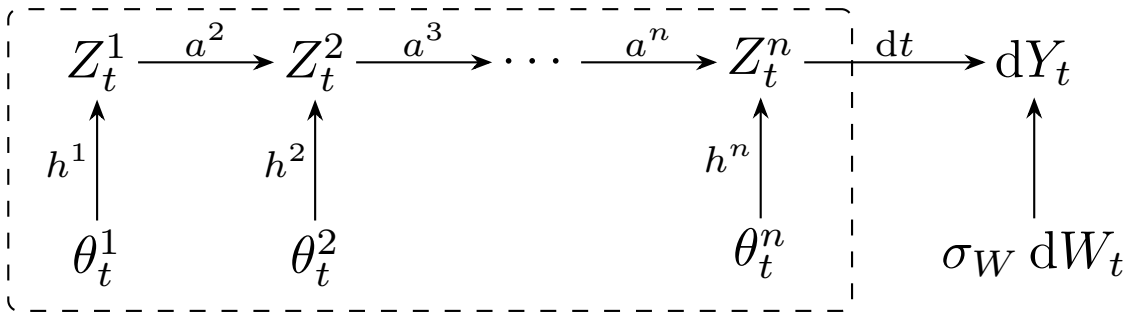
\begin{figure}[t]
\centering
\begin{tikzpicture}[
    >={Stealth[length=4pt]},
    node distance=8mm and 9mm,
    layer/.style={inner sep=1.5pt, minimum height=4.5mm},
    lab/.style={font=\scriptsize, inner sep=1pt},
]
  \node[layer] (Z1) {$Z_t^1$};
  \node[layer, right=of Z1] (Z2) {$Z_t^2$};
  \node[layer, right=of Z2] (Zd) {$\cdots$};
  \node[layer, right=of Zd] (Zn) {$Z_t^n$};
  \node[layer, right=12mm of Zn] (Y) {$\mathrm{d}Y_t$};

  \node[layer, below=of Z1] (th1) {$\theta_t^1$};
  \node[layer, below=of Z2] (th2) {$\theta_t^2$};
  \node[layer, below=of Zn] (thn) {$\theta_t^n$};

  \node[layer, below=of Y] (xi) {$\sigma_W\,\mathrm{d}W_t$};

  \draw[->] (Z1) -- node[lab, above] {$a^2$} (Z2);
  \draw[->] (Z2) -- node[lab, above] {$a^3$} (Zd);
  \draw[->] (Zd) -- node[lab, above] {$a^n$} (Zn);
  \draw[->] (Zn) -- node[lab, above] {$\mathrm{d}t$} (Y);

  \draw[->] (th1) -- node[lab, left] {$h^1$} (Z1);
  \draw[->] (th2) -- node[lab, left] {$h^2$} (Z2);
  \draw[->] (thn) -- node[lab, left] {$h^n$} (Zn);
  \draw[->] (xi)  -- (Y);

  \node[draw, dashed, rounded corners=2pt, inner xsep=9pt, inner ysep=3pt,
        fit=(Z1)(Zn)(th1)(thn)] (latent) {};
\end{tikzpicture}
\caption{Hierarchical observation model~\eqref{eq:nested}--\eqref{eq:observation}.
Each phase $\theta_t^\ell$ enters layer $\ell$ through the carrier $h^\ell$,
and layer $\ell-1$ sets the amplitude of layer $\ell$ through $a^\ell$.
Everything inside the dashed box is latent; only $Y_t$ is observed.}
\label{fig:hierarchy}
\end{figure}

The phases are observed through a hierarchy of $n$ layers. Each layer $\ell$ produces a scalar signal $Z_t^\ell \in \mathbb{R}$, which follows:
\begin{equation}\label{eq:nested}
    Z_t^\ell := a^\ell(Z_t^{\ell-1})\,h^\ell(\theta_t^\ell), \quad Z_t^0:=0, \quad \ell=1,\ldots,n.
\end{equation}
where $h^\ell : \TT \to \RR$ is the \emph{carrier} of the $\ell$-th oscillator and $a^\ell: \RR \to [0, +\infty)$ maps the output of layer $\ell - 1$ to the \emph{amplitude} of layer $\ell$. The last layer is observed in additive noise. In continuous time, the observation is the process $Y_t\in\RR$ defined by
\begin{equation}\label{eq:observation}
  \mathrm{d}Y_t = Z_t^n\,\mathrm{d}t + \sigma_W\,\mathrm{d}W_t,\qquad Y_0 = 0,
\end{equation}
where $W_t$ is a standard Wiener process and $\sigma_W > 0$. Since~\eqref{eq:nested} is deterministic, $Z_t^n = h(\theta_t)$, where $h: \TT^n \to \RR$ denotes the composition of the nested carriers and amplitudes; see Fig.~\ref{fig:hierarchy}.

\begin{assumption}[Model Assumptions]\label{assumption:model}
    (i) Each $h^\ell$ is continuous and $2\pi$-periodic, and each $a^\ell$ is continuous and nonnegative.
    (ii) $\theta_0$, $\{B_t\}$ and $\{W_t\}$ are mutually independent.
    (iii) The frequencies $\{\omega^\ell\}_{\ell = 1}^n$, the noise levels $\sigma_B$ and $\sigma_W$ and the functions $\{a^\ell, h^\ell\}_{\ell = 1}^n$ are known.
\end{assumption}

\begin{remark}[PAC]\label{rem:pac}
    In layer $\ell$ of \eqref{eq:nested}, the carrier $h^\ell(\theta^\ell)$ is modulated by the amplitude $a^\ell(Z^{\ell-1})$, which depends only on the phases of the slower oscillators $\theta^1, \dots, \theta^{\ell-1}$. Thus the amplitude of the faster oscillator is influenced by the phases of the slower oscillators, which is the PAC form of CFC. The phases evolve independently in~\eqref{eq:dynamics}, so PAC is a property of the observation model alone.
\end{remark}

\begin{remark}[Examples]\label{rem:examples}
    The choice $a^\ell(z)=\kappa^\ell(1+\tanh z)$ and $h^\ell(\vartheta)=\sin\vartheta$ with $\kappa^\ell>0$ gives, for $n = 3$,
    \begin{align*}
        Z_t^1 &= \kappa^1\sin\theta_t^1,\\
        Z_t^2 &= \kappa^2(1+\tanh Z_t^1)\sin\theta_t^2,\\
        Z_t^3 &= \kappa^3(1+\tanh Z_t^2)\sin\theta_t^3,\\
        \mathrm{d}Y_t &= Z_t^3\,\mathrm{d}t + \sigma_W\,\mathrm{d}W_t.
    \end{align*}
\end{remark}

\subsection{Problem Statement}
Only the observation $Y_t$ is available, while the intermediate observation process $Z_t^\ell$ and the phases $\theta_t$ are latent. Let $\mathcal{Y}_t = \sigma\{Y_s\}_{0 \le s \le t}$ denote the history of observations up to time $t$. The object of interest is the posterior (filter):
\begin{equation}\label{eq:posterior}
    \pi_t(A) := \Prob(\theta_t\in A \mid \mathcal{Y}_t), \quad A\subset\TT^n \textrm{ Borel},\quad t\ge 0.
\end{equation}

Through \eqref{eq:nested}, $\pi_t$ also determines the conditional distribution of every intermediate signal $Z_t^\ell$ given the observation history.

\medskip
\noindent\textbf{Problem.} Given the observation history $\mathcal{Y}_t$, compute the posterior distribution $\pi_t$ of the hidden phases, and use it to infer the PAC of Remark~\ref{rem:pac}.

\begin{remark}[Deterministic phases]\label{rem:deterministic}
    For $\sigma_B = 0$, \eqref{eq:dynamics} is the rotation $\theta_t = \theta_0 + \omega t \bmod 2\pi$, and $\pi_t$ is the image of the conditional distribution of $\theta_0$ given $\mathcal{Y}_t$ under the deterministic rotation.
\end{remark}
\section{Theory and Main Results}\label{sec:theory}
\subsection{Particle representation of the posterior}\label{sec:particles}
\begin{table}[t]
\caption{Summary of the problem formulation}
\label{tab:notation}
\centering\footnotesize
\setlength{\tabcolsep}{3pt}
\renewcommand{\arraystretch}{1.1}
\newcommand{\grp}[1]{\multicolumn{3}{@{}l}{\textit{#1}}\\}
\begin{tabular*}{\columnwidth}{@{\extracolsep{\fill}}lll@{}}
\toprule
Symbol & Space & Meaning\\
\midrule
\grp{Hidden state and prior}
$\theta_t$ & $\TT^n$ & phases of the $n$ oscillators\\
$\pi_0$ & $\mathcal{P}(\TT^n)$ & law of $\theta_0$\\
\grp{Model functions (known)}
$h^\ell$ & $\TT\to\RR$ & carrier of layer $\ell$\\
$a^\ell$ & $\RR\to[0,\infty)$ & amplitude map of layer $\ell$\\
$h$ & $\TT^n\to\RR$ & composite map, $Z_t^n=h(\theta_t)$\\
\grp{Latent signals}
$Z_t^\ell$ & $\RR$ & output of layer $\ell$, $Z_t^0:=0$\\
\grp{Observation and information}
$Y_t$ & $\RR$ & observation process~\eqref{eq:observation}\\
$\mathcal{Y}_t$ & $\sigma$-algebra & observation history up to $t$\\
\grp{Inference target}
$\pi_t$ & $\mathcal{P}(\TT^n)$ & posterior (filter) of $\theta_t$ given $\mathcal{Y}_t$\\
\grp{Notation}
$T_\#\mu$ & $\mathcal{P}(\TT^n)$ & pushforward of $\mu$ by $T$\\
\bottomrule
\end{tabular*}
\end{table}

\emph{Sampled observation model.}
The model of Section~\ref{sec:problem} is posed in continuous time, so that its parameters do not depend on how the signal is sampled. A filter, however, acts at sampling times $t_k:=k\Delta t$, $k=1,2,\ldots$, on the increments $\Delta Y_k:=Y_{t_k}-Y_{t_{k-1}}$ of the observation process~\eqref{eq:observation}. Replacing $\int_{t_{k-1}}^{t_k}h(\theta_s)\,\dd s$ by its endpoint value gives
\begin{equation}\label{eq:sampled}
    \Delta Y_k = h(\theta_{t_k})\,\Delta t + \sigma\,\xi_k,\qquad \sigma:=\sigma_W\sqrt{\Delta t},
\end{equation}
with $\xi_k$ i.i.d.\ standard normal, independent of $\theta$. This is the only modeling approximation in the paper: it relates~\eqref{eq:sampled} to the continuous-time model and is accurate when $h(\theta_t)$ varies little over a sampling interval, i.e.\ $\omega^n\Delta t\ll1$ and $\sigma_B\sqrt{\Delta t}\ll1$. The results below are stated for~\eqref{eq:sampled} and hold for any $\Delta t$.

\emph{Discrete-time filter.}
Let $\Delta Y_{1:k}:=(\Delta Y_1,\ldots,\Delta Y_k)$. The filter of~\eqref{eq:sampled} is
\begin{equation}\label{eq:filter}
    \tilde\pi_k(A) := \Prob(\theta_{t_k}\in A \mid \Delta Y_{1:k}), \quad A\subset\TT^n \textrm{ Borel},
\end{equation}
with $\tilde{\pi}_0 := \pi_0$. It is the sampled-data counterpart of the continuous-time filter $\pi_t$ in~\eqref{eq:posterior}.

\emph{Particles.}
The posterior is represented by a population of $N$ phase vectors, the \emph{particles} $\{\theta_k^i : 1\le i\le N\}\subset\TT^n$, where $\theta_k^i$ denotes the $i$-th particle at time $t_k$, through the empirical measure $\pi_k^N := \frac1N\sum_{i=1}^N \delta_{\theta_k^i}\approx\tilde\pi_k$.

\emph{Predicted joint law.}
Fix $k\ge1$; all laws below are conditional on $\Delta Y_{1:k-1}$. Let $\PXY$ be the law of $(X,Y):=(\theta_{t_k},\Delta Y_k)$, with marginals the prior $\PX=\Prob(\theta_{t_k}\in\cdot\mid\Delta Y_{1:k-1})$ and the predicted observation law $\PY$, and let $\Pc{y}$ be the conditional law of $X$ given $Y=y$, so that $\tilde\pi_k=\Pc{\Delta Y_k}$. By~\eqref{eq:sampled}, $\PXY(\dd x,\dd y)=g(y\mid x)\,\PX(\dd x)\,\dd y$ with the Gaussian likelihood $g(y\mid x)$ of~\eqref{eq:sampled}, $\PY(\dd y)=p_Y(y)\,\dd y$ with $p_Y(y):=\int g(y\mid x)\,\PX(\dd x)$, and $\Pc{y}=q_y\,\PX$ with $q_y:=g(y\mid\cdot)/p_Y(y)$; $q_y$ is well defined for every $y$ since $p_Y>0$ everywhere by~\eqref{eq:gbound} in the Appendix. Let $\bar X\sim\PX$ be independent of $Y$, so that $(\bar X,Y)\sim\PX\otimes\PY$.

\subsection{Conditional transport map}\label{sec:ctm}

\begin{definition}[Conditional transport map]\label{def:ctm}
    A measurable map $T:\TT^n\times\RR\to\TT^n$, $(\theta,y)\mapsto T(\theta,y)$, \emph{realizes the update} if, for $\PY$-a.e.\ observation value $y$, it pushes the prior forward to the posterior, $T(\cdot,y)_\#\PX=\Pc{y}$; equivalently, $(T(\bar{X},Y),Y)\sim\PXY$ \cite[Sec. 2.3]{aljarrah2024nonlinear}.
\end{definition}

In the context of the graphical model of Fig.~\ref{fig:hierarchy}, we seek a single map $T$ satisfying Definition~\ref{def:ctm}: it takes as input a sample of the root nodes $\theta^1,\ldots,\theta^n$ drawn from the prior, together with the value of the observation $\Delta Y_k$, and outputs a sample of the same nodes conditioned on that value. Applied to every particle, $T$ thus carries the population from the prior to the posterior.

Maps realizing the update are far from unique. The FPF~\cite{yang2013feedback} provides one, to first order in $\Delta t$:
\begin{equation}\label{eq:fpf}
  T_{\mathrm{FPF}}(\theta,\Delta Y)=\theta+\mathsf K(\theta)\bigl(\Delta Y-\tfrac12(h(\theta)+\hat h)\Delta t\bigr)\bmod2\pi,
\end{equation}
with $\hat h:=\int h\,\dd\PX$ the predicted observation rate and a gain $\mathsf K:\TT^n\to\RR^n$ obtained from the prior density through a Poisson equation on $\TT^n$~\cite{tilton2013multi}. Each particle is an oscillator that adjusts its phases in proportion to the innovation, as in a population of phase oscillators driven by a common input. The correction in~\eqref{eq:fpf} is linear in the observation, and the gain requires the prior density, which must be approximated from the particles (Section~\ref{sec:enkf}).

The OT approach selects instead the map that moves the particles the least and is derived in three steps:

\emph{(1) Least-cost map}: Displacements of a phase are measured along the circle: for $x\in\RR$, let $\wrap{x}\in[-\pi,\pi)$ be its representative modulo $2\pi$. On $\TT^n$, $d(\theta,\vartheta)^2:=\sum_{\ell=1}^n \wrap{\theta^\ell-\vartheta^\ell}^2$ is the squared geodesic distance on the flat torus, and the cost is $c(\theta,\vartheta):=\frac{1}{2}d(\theta,\vartheta)^2$. The OT map is the solution of
\begin{equation}\label{eq:monge}
\min_T\ \E\bigl[c(\bar X,T(\bar X,Y))\bigr]
\quad\text{s.t. $T$ realizes the update.}
\end{equation}
Its value is at least $\E[C(Y)]$, where $C(y):=\min_{\gamma}\int c\,\dd\gamma$
over couplings $\gamma$ of $\PX$ and $\Pc{y}$.

\emph{(2) Constraint to potential}: For $\phi:\TT^n\to\RR$, its $c$-transform is
\begin{equation}\label{eq:cTrans}
    \phi^c(\theta):=\inf_{\vartheta\in\TT^n}\left\{c(\theta,\vartheta)-\phi(\vartheta)\right\},
\end{equation}
and $\phi$ is \emph{$c$-concave} if $\phi=\psi^c$ for some $\psi:\TT^n\to\RR$. For $f:\TT^n\times\RR\to\RR$, its $c$-transform is denoted by $(f(\cdot, y))^c$. By Kantorovich duality (Lemma~\ref{lem:dual} in the Appendix), $C(y)$ is the maximum of $\int\phi\,\dd\Pc{y}+\int\phi^c\,\dd\PX$ over $c$-concave potentials $\phi$. The constraint is thereby traded for an unknown potential, and the posterior enters only through an expectation.

\emph{(3) A problem posed on samples}: Replacing the infimum over $\vartheta$ in~\eqref{eq:cTrans} by an infimum over maps $\vartheta=T(\theta,y)$ turns the dual problem of step (2) into a max-min problem over potentials and maps~\cite{makkuva2020optimal,taghvaei2022optimal}, and doing
this for all $y$ at once~\cite{aljarrah2024nonlinear} gives the objective:
\begin{equation}\label{eq:objective}
\begin{aligned}
    J(f,T) &= \E\left[c(\bar{X},\bar{T}) - f(\bar{T},Y)\right] + \E\left[f(X,Y)\right],\\
    \bar{T} &:= T(\bar{X},Y),
\end{aligned}
\end{equation}
and consider
\begin{equation}\label{eq:maxmin}
    \sup_{f\in\cF}\inf_{T}J(f,T),
\end{equation}
where $T$ ranges over measurable maps and $\cF$ is the class of jointly measurable $f$ with $f(\cdot,y)$ $c$-concave for every $y$ and $\E[\sup_x|f(x,Y)|]<\infty$. A \emph{solution} is a pair $(f^*,T^*)$ such that $f^*$ attains the supremum and $T^*$ attains $\inf_TJ(f^*,T)$. Lemma~\ref{lem:reduction} in the Appendix shows that the inner minimization decouples across observation values, so that the value of~\eqref{eq:maxmin} is $\E[C(Y)]$, the lower bound in step~(1).

The main result is that the max-min problem~\eqref{eq:maxmin} is well posed on the torus, and that its solution is the OT map of step~(1), described by the following theorem.

\begin{theorem}[OT update on $\TT^n$]\label{thm:otupdate}
    Suppose $\PX$ is absolutely continuous with respect to the Lebesgue measure on $\TT^n$. Then~\eqref{eq:maxmin} admits a solution $(f^*,T^*)$; $T^*$ is unique $\PX\otimes\PY$-a.e. and for $\PY$-a.e. $y$:
    \begin{enumerate}
        \item[(i)] $T^*(\cdot,y)_\#\PX=\Pc{y}$; in particular, the update $\theta\mapsto T^*(\theta,\Delta Y_k)$ pushes the prior $\PX$ forward to the posterior $\tilde\pi_k$;
        \item[(ii)] $T^*(\cdot,y)$ is the optimal transport map from $\PX$ to $\Pc{y}$ for the cost $c$; in particular, $T^*$ solves~\eqref{eq:monge}, with optimal cost $\E[C(Y)]$; 
        \item[(iii)] $T^*(\theta,y)=\theta-\nabla_\theta\psi^*(\theta,y) \bmod 2\pi$ for $\PX$-a.e. $\theta$, where $\psi^*(\cdot,y) := f^*(\cdot,y)^c$ is Lipschitz, $\nabla_\theta\psi^*(\theta,y) \in [-\pi,\pi]^n$ and $c(\theta,T^*(\theta,y))=\tfrac12\|\nabla_\theta\psi^*(\theta,y)\|^2$.
    \end{enumerate}
\end{theorem}
\begin{proof}
    See Appendix~\ref{app:thm}.
\end{proof}
\begin{remark}[Absolute continuity]\label{rem:abscont}
    The hypothesis holds for every $k$ if $\pi_0$ is absolutely continuous, since rotations and Bayesian updates preserve absolute continuity. If $\sigma_B > 0$, it holds for every $k$ regardless of $\pi_0$ since the Brownian motion has a smooth transition density.
\end{remark}

\begin{remark}[Relation to prior work]\label{rem:compare}
    Theorem~\ref{thm:otupdate} extends the conditional OT map \cite[Prop.~2.3]{aljarrah2024nonlinear}, proved in $\RR^n$ via Brenier's theorem, to the torus $\TT^n$, where McCann's theorem \cite{mccann2001polar} provides the corresponding result. For periodic measures, the existence of an optimal transport map in Brenier form is established in \cite{cordero1999transport}. Compactness of $\TT^n$ removes the finite second moment assumption required by Brenier's theorem as well as the density assumption on $\Pc{y}$, as McCann's theorem requires absolute continuity of the source only.
\end{remark}
\section{Algorithms}\label{sec:algorithms}
Both algorithms propagate the particles through the same prediction step and differ in the map used for the update. Given $\{\theta_{k-1}^i\}_{i=1}^N$, the predicted particles are
\begin{equation}\label{eq:prediction}
  \theta_{k|k-1}^i=\theta_{k-1}^i+\omega\Delta t+\sigma_B\sqrt{\Delta t}\,B^i\bmod 2\pi,
\end{equation}
with $B^i\sim N(0,I)$ i.i.d. Below, $\theta^i$ is short for $\theta_{k|k-1}^i$ and $\theta^{\ell,i}$ denotes its $\ell$-th phase.

\subsection{Ensemble Kalman filter}\label{sec:enkf}
The gain $\mathsf K(\theta)$ in~\eqref{eq:fpf} is a function on $\TT^n$ that depends on the prior density. The simplest approximation replaces it by a constant, its average over the particles. On $\RR^n$ this average is $\sigma_W^{-2}$ times the covariance between the state and $h$; on $\TT^n$ we use the same formula with deviations taken along the circle, $\hat{\mathsf K}:=\mathsf C_N/\sigma_W^{2}$ with
\begin{equation}\label{eq:constgain}
  \mathsf C_N:=\frac{1}{N-1}\sum_{i=1}^N\wrap{\ \theta^i-\bar\theta\ }\bigl(h(\theta^i)-\hat h_N\bigr),
\end{equation}
where $\hat h_N:=\frac1N\sum_i h(\theta^i)$, the wrap $\wrap{\cdot}$ acts coordinate-wise, and $\bar\theta\in\TT^n$ is the circular mean of the particles, $\bar\theta^\ell:=\arg\sum_i e^{\mathrm{i}\theta^{\ell,i}}$. With $\hat{\mathsf K}$ in place of $\mathsf K$, \eqref{eq:fpf} is a deterministic form of the ensemble Kalman filter (EnKF). In Section~\ref{sec:numerical} we use its stochastic form with perturbed observations~\cite{Evensen2003},
\begin{equation}\label{eq:enkf}
  \theta_k^i=\theta^i+\mathsf K_N\bigl(\Delta Y_k-\hat Y^i\bigr)\bmod 2\pi,
\end{equation}
where $\hat Y^i:=h(\theta^i)\,\Delta t+\sigma\hat\xi^i$ is a simulated observation with $\hat\xi^i\sim N(0,1)$ i.i.d., and the gain is $\mathsf K_N:=\mathsf C_N/(\mathsf V_N\,\Delta t+\sigma_W^2)$ with $\mathsf V_N:=\frac{1}{N-1}\sum_i(h(\theta^i)-\hat h_N)^2$; as $\Delta t\to0$, $\mathsf K_N\to\hat{\mathsf K}$. The update~\eqref{eq:enkf} shifts every particle along the same direction $\mathsf C_N$, by an amount that is linear in the observation, and costs one pass over the particles. It is accurate when the prior is concentrated and $h$ is close to linear over it; for a broad prior or a strongly nonlinear $h$ it does not realize the update. The EKF~\cite{Jazwinski1970}, which replaces the particles by a mean and a covariance and $h$ by its linearization at the mean, is included in Section~\ref{sec:numerical} as a second Gaussian baseline.

\subsection{OT particle filter}\label{sec:otpf}
\begin{lemma}[Displacement form]\label{lem:displacement}
    Every measurable $T:\TT^n \to \TT^n$ can be written uniquely as $T(\theta)=\theta-U(\theta)\bmod 2\pi$ with a measurable $U:\TT^n\to[-\pi,\pi)^n$, and then $c(\theta,T(\theta))=\tfrac12\|U(\theta)\|^2$.
\end{lemma}
\begin{proof}
Set $U^\ell(\theta):=\wrap{\theta^\ell-T^\ell(\theta)}$. Uniqueness holds because $\wrap{\cdot}$ selects a unique representative, and $d(\theta,T(\theta))^2=\sum_\ell\wrap{\theta^\ell-T^\ell(\theta)}^2=\|U(\theta)\|^2$.
\end{proof}

By Lemma~\ref{lem:displacement}, the minimization in~\eqref{eq:maxmin} may be carried
out over displacement fields $U$ with cost $\tfrac12\|U\|^2$ without loss of
optimality, which is the parametrization used in Algorithm~\ref{alg:otpf}. The potential $f_\alpha$ and the displacement $U_\beta$ are neural networks with inputs $(\cos\theta,\sin\theta, y)$, so that they are periodic in $\theta$ by construction, and $T_\beta(\theta,y):=\theta-U_\beta(\theta,y)\bmod 2\pi$. The resulting filter is summarized in Algorithm~\ref{alg:otpf}. In Algorithm~\ref{alg:otpf}, the pairs $(\theta^i,\hat Y^i)$ are samples of $\PXY$ and the pairs $(\theta^i,\tilde Y^i)$ approximate samples of $\PX\otimes\PY$, so that $J_N$ is the sample version of $J$ in~\eqref{eq:objective}; the wrap in $J_N$ accounts for outputs of $U_\beta$ outside $[-\pi,\pi)^n$, by Lemma~\ref{lem:displacement}.

\begin{algorithm}[!t]
\caption{OT particle filter on $\TT^n$}\label{alg:otpf}
\noindent\textbf{Requirement}: model parameters $\omega$, $\sigma_B$,
$\sigma_W$, $\Delta t$, $\{a^\ell, \allowbreak h^\ell\}_{\ell=1}^n$; networks $f_\alpha$, $U_\beta$;
$N$, $K_{\mathrm{in}}$, $K_{\mathrm{out}}$\\
\textbf{Input}: initial law $\pi_0$; observations $\Delta Y_1,\Delta Y_2,\ldots$\\
\textbf{Output}: particles $\{\theta_k^i\}_{i=1}^N$ approximating
$\tilde\pi_k$, $k=1,2,\ldots$
\begin{enumerate}
\item \textbf{Initialization}: sample $\theta_0^i\sim\pi_0$ i.i.d., and set
$f_\alpha\equiv0$ and $U_\beta\equiv0$ so that $T_\beta$ is the identity map.
\item \textbf{Iterate} for $k=1,2,\ldots$:
\begin{itemize}
\item \emph{Prediction}: compute $\theta_{k|k-1}^i$, $i=1,\ldots,N$, by~\eqref{eq:prediction}.
\item \emph{Simulation}: for $i=1,\ldots,N$,
\[
  \hat Y^i=h(\theta_{k|k-1}^i)\,\Delta t+\sigma\hat\xi^i,
\]
with $\hat\xi^i\sim N(0,1)$ i.i.d.\ and $\sigma:=\sigma_W\sqrt{\Delta t}$.
\item \emph{Training}: reset the output layers of $f_\alpha$ and $U_\beta$ to
zero, keeping the hidden layers from step $k-1$. With
$\theta^i:=\theta_{k|k-1}^i$, approximately solve
$\max_\alpha\min_\beta J_N(\alpha,\beta)$, where
\begin{align*}
J_N:=\frac1N\sum_{i=1}^N\Bigl[&f_\alpha(\theta^i,\hat Y^i)
+\tfrac12\bigl\|\wrap{U_\beta(\theta^i,\tilde Y^i)}\bigr\|^2\\
&-f_\alpha\bigl(T_\beta(\theta^i,\tilde Y^i),\tilde Y^i\bigr)\Bigr]
\end{align*}
and $\tilde Y^i:=\hat Y^{\tau(i)}$ for a random permutation $\tau$, by
$K_{\mathrm{out}}$ rounds, each on a new minibatch with a new permutation and
consisting of $K_{\mathrm{in}}$ descent steps in $\beta$ followed by one
ascent step in $\alpha$.
\item \emph{Update}: for $i=1,\ldots,N$,
\[
  \theta_k^i=T_\beta(\theta_{k|k-1}^i,\Delta Y_k).
\]
\end{itemize}
\item \textbf{Output}: the empirical measure
$\pi_k^N=\frac1N\sum_{i=1}^N\delta_{\theta_k^i}$ approximates $\tilde\pi_k$.
\end{enumerate}
\end{algorithm}

\begin{remark}[Sources of error]\label{rem:error}
    Algorithm~\ref{alg:otpf} departs from the exact solution of~\eqref{eq:maxmin} in two ways: $f_\alpha$ and $U_\beta$ are restricted to neural network classes, with $f_\alpha$ not constrained to be $c$-concave, and the max-min problem is solved by finitely many gradient steps. In $\RR^n$, the resulting error of the map is bounded by the optimality gap of the trained pair~\cite[Prop.~2.4]{aljarrah2024nonlinear}, provided $\tfrac12\|x\|^2-f_\alpha(x,y)$ is strongly convex in $x$. The analogous bound on $\TT^n$ is left for future work, and the accuracy of the learned map is instead assessed against a reference filter in Section~\ref{sec:numerical}.
\end{remark}

\section{Numerical Experiments}\label{sec:numerical}
We present the numerical results in two parts. Section~\ref{sec:nested} compares Algorithm~\ref{alg:otpf} with the EKF and the stochastic EnKF of Section~\ref{sec:enkf}, on the three-layer model of Remark~\ref{rem:examples}; Section~\ref{sec:pac} analyzes the PAC of Remark~\ref{rem:pac} from the posterior.

\subsection{Nested model: comparison with Kalman filters}
\label{sec:nested}
\emph{Setup.}
$n=3$, $\omega=(0.2,1,5)$~rad/s, $a^\ell(z)=\kappa^\ell(1+\tanh z)$ and $h^\ell=\sin$ as in Remark~\ref{rem:examples}, with $\kappa^\ell$ drawn once per seed from $1+N(0,1)$ conditioned on $\kappa^\ell>0$ and treated as known.
The truth is simulated from~\eqref{eq:dynamics} at the sampling times and the data from the sampled model~\eqref{eq:sampled}, with $\Delta t\in\{0.2,1\}$~s over $[0,100]$~s; $\pi_0=N(0,I)$ wrapped on $\TT^3$. The noise is fixed per sample: the standard deviation of $\Delta Y_k/\Delta t$ is $0.1$ in every configuration, i.e.\ $\sigma_W=0.1\sqrt{\Delta t}$. Four configurations R1--R4 vary the phase diffusion per step, $\sigma_B\sqrt{\Delta t}\in\{0.22,0.45,1,2\}$~rad, through $(\sigma_B,\Delta t)=(0.5,0.2),(1,0.2),(1,1),(2,1)$.
\emph{OT}: $N=500$; $f_\alpha,U_\beta$ are networks with a linear input layer and one hidden layer of width $64$, ReLU activations and a residual connection and inputs $(\cos\theta,\sin\theta,y)$, where $y$ is the normalized increment $\Delta Y_k/\Delta t$; the output of $U_\beta$ is passed through $\pi\tanh(\cdot)$, so the displacement lies in $[-\pi,\pi]^n$ as in Lemma~\ref{lem:displacement}; $K_{\rm out}=200$ rounds over minibatches of $128$ pairs, $K_{\rm in}=10$, Adam with step $10^{-3}$, no regularization; the cost in $J_N$ is divided by $n$, which rescales $f_\alpha$ and leaves the minimizing map unchanged; initialization and warm start as in Algorithm~\ref{alg:otpf}. The per-step reset of the output layers there is what makes the filter reliable across seeds.
\emph{EnKF}: $N=500$, update~\eqref{eq:enkf} with perturbed observations and anomalies taken as wrapped differences from the circular ensemble mean. \emph{EKF}: linearization at the mean, state update taken modulo $2\pi$, Joseph-form update, process-covariance floor $10^{-4}\Delta t\,I$. \emph{Reference}: a bootstrap particle filter~\cite{Gordon1993} with $N=20\,000$ ($5\,000$ for the $500$-step runs) and systematic resampling; it is consistent for $\tilde\pi_k$ since $\sigma_B>0$.

\begin{figure}[t]
  \centering
  \includegraphics[width=\columnwidth]{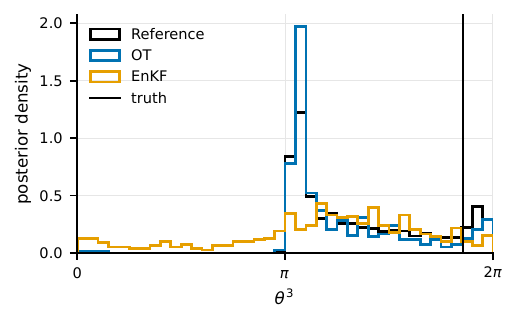}
  \caption{Posterior of the fast phase $\theta^3$ at one step of an R3 run (seed 0, $t=68$~s, the step at which the reference posterior is most spread): histograms of the reference, OT and EnKF clouds; vertical line: truth. The reference has a main mode above $\pi$ and a second one below $2\pi$; the OT cloud reproduces both but over-weights the first; the EnKF cloud is spread over the whole circle.}
  \label{fig:run}
\end{figure}

\emph{Metric.}
Let $d$ be the geodesic distance on $\TT^3$ of Section~\ref{sec:ctm}, $X,X'$ independent draws from a filter's cloud at $t_k$ and $Z,Z'$ from the reference cloud. We report the energy distance~\cite{Szekely2013} computed with $d$, $\mathcal E:=2\,\E\,d(X,Z)-\E\,d(X,X')-\E\,d(Z,Z')$, as a measure of discrepancy between the two clouds: it compares the whole posterior rather than a point estimate, and it is zero when the two laws coincide. It is averaged over the second half of each run (after the transient) and given as the median and interquartile range over seeds. With the geodesic distance it does not separate all pairs of laws, so a small value is necessary but not sufficient for agreement; Fig.~\ref{fig:run} shows the clouds at one step.

\begin{table}[t]
  \centering
  \caption{Energy distance to the reference posterior, median (interquartile range) over $5$ seeds, second half of each run. Bold: interquartile range below those of both other filters. Runs with $\Delta t=0.2$ have $500$ steps, with $\Delta t=1$ $100$ steps.}
  \label{tab:regime}
  \footnotesize
  \setlength{\tabcolsep}{2pt}
  \begin{tabular}{@{}llccc@{}}
\toprule
config & $\sigma_B\sqrt{\Delta t}$ & OT & EnKF & EKF\\
\midrule
R1 & 0.22 & 0.170\,{\scriptsize(0.167--0.299)} & 0.176\,{\scriptsize(0.155--0.205)} & 0.570\,{\scriptsize(0.529--0.611)}\\
R2 & 0.45 & \textbf{0.178}\,{\scriptsize(0.148--0.183)} & 0.426\,{\scriptsize(0.361--0.574)} & 1.146\,{\scriptsize(1.102--1.167)}\\
R3 & 1.00 & \textbf{0.042}\,{\scriptsize(0.038--0.048)} & 0.513\,{\scriptsize(0.407--0.573)} & 0.782\,{\scriptsize(0.616--0.812)}\\
R4 & 2.00 & \textbf{0.026}\,{\scriptsize(0.025--0.026)} & 0.432\,{\scriptsize(0.417--0.433)} & 0.519\,{\scriptsize(0.515--0.532)}\\
\bottomrule
\end{tabular}

\end{table}

\begin{figure}[t]
  \centering
  \includegraphics[width=\columnwidth]{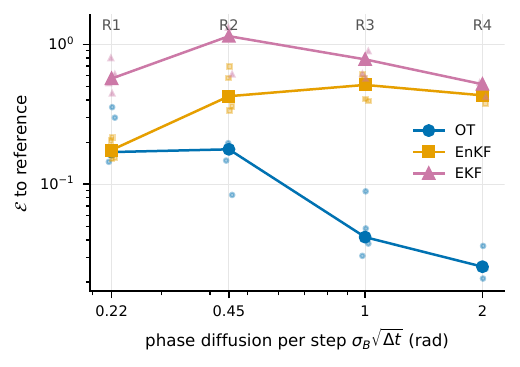}
  \caption{Energy distance to the reference posterior against the phase diffusion per step (large markers: medians over $5$ seeds, small: seeds).}
  \label{fig:regime}
\end{figure}

\emph{Results.}
Table~\ref{tab:regime} and Fig.~\ref{fig:regime} show that the ranking of the filters changes with the phase diffusion per step, $\sigma_B\sqrt{\Delta t}$. At $0.22$~rad (R1) the EnKF and the OT filter are equally close to the reference ($0.18$ against $0.17$). From $0.45$~rad on, the OT filter is $2.4$ times closer to the reference than the EnKF in R2 and $12$ and $17$ times closer in R3 and R4, with disjoint interquartile ranges, while the EKF is the worst of the three.

Fig.~\ref{fig:run} shows why, at one step of an R3 run. The observation fixes
the product $a^3(Z^2)\sin\theta^3$ up to noise. Its sign confines $\theta^3$
to half of the circle, here $(\pi,2\pi)$, and for a given amplitude the
equation $\sin\theta^3=y/a^3$ has two solutions there, mirror images about
$3\pi/2$; the uncertainty of the amplitude, which depends on the slower
phases, spreads the mass between them. The reference posterior has this
shape: a main mode just above $\pi$, a second one just below $2\pi$, near the
true phase, and a shoulder in between. The OT cloud has the same support, the
same two modes and the shoulder, with too much weight on the main mode. The
EnKF cloud is spread over the whole circle, including the half that the
observation excludes: the update~\eqref{eq:enkf} shifts every particle along
one direction and cannot concentrate a broad cloud onto such a shape. Under
weak phase noise the predicted cloud is already narrow and this limitation
does not matter, which is consistent with R1. In short, under weak phase
noise the EnKF is as accurate as the OT filter; under strong phase noise the
OT filter is the only one of the three that stays close to the reference.

\subsection{Phase-amplitude coupling from the posterior}
\label{sec:pac}
\begin{figure*}[t]
  \centering
  \includegraphics[width=\textwidth]{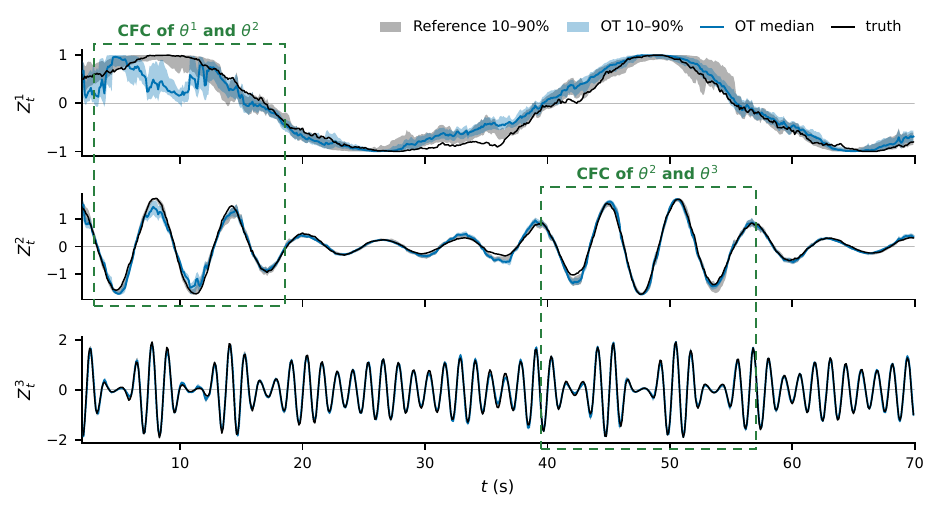}
  \caption{Latent layers and PAC in the illustration run ($\kappa=(1,1,1)$, $\sigma_B=0.1$, $\Delta t=0.1$~s, noise as in Section~\ref{sec:nested}). Truth (black), OT median and $10$--$90\%$ band (blue), reference band (grey); dashed boxes: the two couplings of Remark~\ref{rem:pac}. Only the increments $\Delta Y_k$, noisy samples of $Z^3$, are observed.}
  \label{fig:pac}
\end{figure*}

By~\eqref{eq:nested}, the posterior of $\theta_t$ determines the conditional law of every layer $Z^\ell_t$ given the observations, so the PAC of Remark~\ref{rem:pac} can be read from the particles. Fig.~\ref{fig:pac} plots this on an example run over $70$~s, i.e.\ two periods of $\theta^1$. The OT posterior of $Z^3$ follows the observed fast oscillation, that of $Z^2$ recovers the bursts of the middle oscillator, which occur during the positive half-cycle of $Z^1$, and that of $Z^1$ recovers the slow envelope itself, with a band that reflects the slow drift of $\theta^1$. The dashed boxes mark the two couplings: the nesting of a slow phase, a modulated intermediate rhythm and a fast carrier is reconstructed from the single scalar observation.

\section{Conclusions}\label{sec:conclusion}
This paper proposed a novel graphical model of phase-amplitude coupling (PAC): the phases of $n$ oscillators form a nested hierarchy in which each layer sets the amplitude of the next, and only the last layer is observed. The coupling is thus part of the generative model, and it is read from the posterior of the latent layers, which a nonlinear filter on the torus provides. For this problem, the optimal transport (OT) map was shown to exist uniquely and to be a gradient displacement, learned from simulations without evaluating the likelihood. In an example with three nested phases, the posterior recovers the slow envelope, the modulated intermediate rhythm and the fast carrier from the single observed signal. The ensemble Kalman filter (EnKF) matches the OT filter under weak phase noise, but with stronger phase noise making the posterior possibly multimodal, the OT filter is about $2$ to $17$ times closer to the reference. Two directions follow. The first is to learn the coupling, assumed known here, from the recorded rhythms. The second is an error bound for the learned map on the torus, which would complement the well-posedness result.

\appendix
Throughout the appendix, $g(y\mid\theta):=\varphi_\sigma(y-h(\theta)\Delta t)$ denotes the likelihood of~\eqref{eq:sampled}, with $\varphi_\sigma$ the $N(0,\sigma^2)$ density. Since $\TT^n$ is compact and $h$ is continuous, $\|h\|_\infty<\infty$, so $g$ is continuous on $\RR\times\TT^n$ and
\begin{equation}\label{eq:gbound}
  \frac{1}{\sqrt{2\pi}\,\sigma}\exp\Bigl(-\frac{(|y|+\|h\|_\infty\Delta t)^2}{2\sigma^2}\Bigr)\ \le\ g(y\mid\theta)\ \le\ \frac{1}{\sqrt{2\pi}\,\sigma}.
\end{equation}

Moreover, the representative $\wrap{x}$ of $x\in\RR$ satisfies
\begin{equation}\label{eq:wrap}
    |\wrap{x}|\le|x|, \quad \textrm{with equality if and only if } |x|\le\pi.
\end{equation}

\subsection{Lemmas on fixed-$y$ duality}\label{app:lem}
\begin{lemma}[Fixed-$y$ duality]\label{lem:dual}
    For every $y\in\RR$, $C(y)$ equals
    \begin{equation}\label{eq:dual}
        \max_{\phi\ c\text{-concave}}\Bigl\{\int_{\TT^n}\phi\ \dd\Pc{y}+\int_{\TT^n}\phi^c\ \dd\PX\Bigr\},
    \end{equation}
    and the maximum is attained.
\end{lemma}
\begin{proof}
    Since $\TT^n$ is a compact metric space, hence Polish, and $c$ is continuous and bounded, Kantorovich duality~\cite[Thm.~5.10 (iii)]{villani2009optimal} gives the result.
\end{proof}

\begin{lemma}[Reduction to fixed-$y$ duality]\label{lem:reduction}
For every $f\in\cF$,
\begin{equation}\label{eq:reduction}
\begin{aligned}
    \inf_T J(f,T) &= \E\Big[\int_{\TT^n} f(\cdot,Y)\,\dd\Pc{Y}\\
                  &+\int_{\TT^n}\big(f(\cdot,Y)\big)^c\,\dd\PX\Big].
\end{aligned}
\end{equation}
Consequently, $\sup_{f\in\cF}\inf_T J(f,T) = \E[C(Y)]$, and the
supremum is attained.
\end{lemma}
\begin{proof}
Write $Q_y:=\Pc{y}$.
Define $\Phi_y(\phi) :=\int_{\TT^n}\phi\ \dd Q_y+\int_{\TT^n}\phi^c\ \dd\PX$ for the objective in~\eqref{eq:dual}, and $\psi_f(\theta,y):=f(\cdot,y)^c(\theta)$. We utilize the following standard facts; the proof has five steps.
\begin{enumerate}
    \item [(a)] Every $c$-concave $\phi$ is $\pi\sqrt{n}$-Lipschitz, hence continuous and bounded \cite[Lems.~1--2]{mccann2001polar};
    \item [(b)] For bounded $\phi_1,\phi_2$ and $a \in \RR$, $\|\phi_1^c-\phi_2^c\|_\infty\le\|\phi_1-\phi_2\|_\infty$, $(\phi_1+a)^c=\phi_1^c-a$, $\phi_1^c(\theta)+\phi_1(\vartheta)\le c(\theta, \vartheta)$, and $\phi_1$ $c$-concave iff $\phi_1 = \phi_1^{cc}$ \cite[Ch.~5]{villani2009optimal};
    \item [(c)] If $(\Omega,\Sigma)$ is a measurable space, $K$ is compact metrizable and $\Lambda:\Omega\times K\to\RR$ is measurable in $\omega$ and continuous in $k$, then $\omega\mapsto\max_{k\in K}\Lambda(\omega,k)$ is measurable and has a measurable maximizer \cite[Thm.~18.19]{aliprantis2006infinite}; in particular, $\Lambda$ is jointly measurable as a Carath\'eodory function \cite[Lem.~4.51]{aliprantis2006infinite}.
\end{enumerate}

\emph{Step 1 (measurability).} For $f\in\cF$, the sections $f(\cdot,y)$ are continuous by (a). Hence, picking $\Theta_0\subset\TT^n$ countable and dense,
$\psi_f(\theta,y)=\inf_{\vartheta\in\Theta_0}\{c(\theta,\vartheta)-f(\vartheta,y)\}$ is jointly measurable, and $|\psi_f(\theta,y)|\le\sup_x|f(x,y)|$, which is integrable under $\PY$ by the definition of $\cF$.

\emph{Step 2 ($\ge$ in~\eqref{eq:reduction}).} By~\eqref{eq:cTrans}, for every measurable $T$ and every $(\theta,y)$,
\begin{equation}\label{eq:pw}
    f(T(\theta,y),y)\le c(\theta,T(\theta,y))-\psi_f(\theta,y).
\end{equation}
Taking expectations under $\PX\otimes\PY$ and using $\E[f(X,Y)]=\iint f(x,y)\,Q_y(\dd x)\,\PY(\dd y)$, gives the $\ge$ direction of~\eqref{eq:reduction}.

\emph{Step 3 ($\le$ in~\eqref{eq:reduction}).} The function $((\theta, y),\vartheta)\mapsto c(\theta,\vartheta)-f(\vartheta,y)$ is jointly measurable and continuous in $\vartheta$. By (c), there is a measurable $T_f$ with equality in~\eqref{eq:pw} for every $(\theta,y)$, so $J(f,T_f)$ equals the right-hand side of~\eqref{eq:reduction}, which proves it. In particular, $T$ attains $\inf_TJ(f, T)$ iff equality holds in~\eqref{eq:pw} $\PX\otimes\PY$-a.e.

\emph{Step 4 (measurable optimal potentials).} Fix $\theta_0$ and let $\mathcal{A}:=\{\phi\ c\text{-concave}:\phi(\theta_0)=0\}\subset C(\TT^n)$. By (a), $\mathcal{A}$ is bounded and equicontinuous; by (b), it is closed. Hence it is compact by the Arzel\`a--Ascoli theorem. By (b), $\Phi_y(\phi-a) = \Phi_y(\phi)$, so the maximum in~\eqref{eq:dual} is attained in $\mathcal{A}$. Moreover, $|\Phi_y(\phi)-\Phi_y(\phi')|\le2\|\phi-\phi'\|_\infty$, hence continuous in $\phi$. By~\eqref{eq:gbound} and dominated convergence, $y\mapsto\Phi_y(\phi)$ is continuous, in particular measurable. By (c) and Lemma~\ref{lem:dual}, $y\mapsto C(y) = \max_{\mathcal{A}}\Phi_y$ is measurable and there is a measurable $y\mapsto\phi_y\in\mathcal{A}$ with $\Phi_y(\phi_y)=C(y)$ for every $y$. Set $f^*(\theta,y):=\phi_y(\theta)$. It is measurable in $y$ and continuous in $\theta$, hence jointly measurable by (c), and bounded, thus $f^*\in\cF$.

\emph{Step 5 (conclusion).} By~\eqref{eq:reduction}
$\inf_TJ(f,T)=\int\Phi_y(f(\cdot,y))\,\allowbreak\PY(\dd y)$. By Lemma~\ref{lem:dual}, $\Phi_y(f(\cdot,y))\le C(y)$ for every $y$, with equality for $f=f^*$. Hence $\sup_{f\in\cF}\inf_TJ(f,T)=\E[C(Y)]$, attained at $f^*$. Moreover, $f$ attains the supremum iff $f(\cdot, y)$ is optimal in~\eqref{eq:dual} for $\PY$-a.e. $y$. 
\end{proof}

\subsection{Proof of Theorem~\ref{thm:otupdate}}\label{app:thm}

We keep the notation $Q_y$, $\Phi_y$, $\psi_f$, \eqref{eq:pw} and the facts (a)--(c) of Appendix~\ref{app:lem}, and let $f^*$ be the potential constructed in Appendix~\ref{app:lem}, Step~4. 
 
\emph{Step 1 (the map $T_f$).} Let $f\in\cF$, and let $T_f$ be the measurable minimizer of Appendix~\ref{app:lem}, Step~3, so that equality holds in~\eqref{eq:pw} at every $(\theta,y)$. By Appendix~\ref{app:lem}, Step~1, and (a), each section $\psi_f(\cdot,y)=f(\cdot,y)^c$ is $\pi\sqrt n$-Lipschitz, and so is its lift to $\RR^n$. By Rademacher's theorem \cite[Lem.~4]{mccann2001polar} and the absolute continuity of $\PX$, for every $y$ the set $D_f^y$ of points $\theta$ at which $\psi_f(\cdot,y)$ is differentiable has full $\PX$-measure.
 
\emph{Step 2 (equality in~\eqref{eq:pw}).} Fix $y$ and $\theta\in D_f^y$, and write $\phi:=f(\cdot,y)$ and $\psi:=\psi_f(\cdot,y)$. Since $\phi$ is continuous and $\TT^n$ is compact, the infimum defining $\psi(\theta)$ in~\eqref{eq:cTrans} is attained at some $\vartheta$. Let $x$ be a lift of $\theta$ and $w$ a lift of $\vartheta$ with $\|x-w\|=d(\theta,\vartheta)$; by~\eqref{eq:wrap}, such a $w$ exists and each coordinate of $x-w$ lies in $[-\pi,\pi]$. For every $x'\in\RR^n$, by~\eqref{eq:cTrans} and $c(x',\vartheta)\le\tfrac12\|x'-w\|^2$,
\[
  \psi(x')\le c(x',\vartheta)-\phi(\vartheta)\le\tfrac12\|x'-w\|^2-\phi(\vartheta),
\]
with equality at $x'=x$. Thus $x'\mapsto\psi(x')-\tfrac12\|x'-w\|^2$ attains its maximum at $x$, where both terms are differentiable, so $\nabla\psi(\theta)=x-w$. Hence the minimizer is unique and equals $\theta-\nabla_\theta\psi_f(\theta,y)\bmod2\pi$; in particular $T_f(\theta,y)=\theta-\nabla_\theta\psi_f(\theta,y)\bmod2\pi$, $\nabla_\theta\psi_f(\theta,y)=x-w\in[-\pi,\pi]^n$ and $c(\theta,T_f(\theta,y))=\tfrac12\|\nabla_\theta\psi_f(\theta,y)\|^2$ (cf.\ \cite[Lem.~7]{mccann2001polar}). Hence, for $\theta\in D_f^y$, equality holds in~\eqref{eq:pw} iff $T(\theta,y)=T_f(\theta,y)$.
 
\emph{Step 3 (fixed $y$).} Fix $y$ with $f(\cdot,y)$ optimal in~\eqref{eq:dual}, and let $\gamma$ be optimal for $C(y)$. Since $f(\vartheta,y)+\psi_f(\theta,y)\le c(\theta,\vartheta)$ by (b), and both sides have the same $\gamma$-integral by Lemma~\ref{lem:dual}, equality holds $\gamma$-a.e. By Step~2, $\gamma=(\mathrm{id},T_f(\cdot,y))_\#\PX$ (cf.\ \cite[Thms.~8--9]{mccann2001polar}). Consequently:
(P1) $T_f(\cdot,y)_\#\PX=Q_y$;
(P2) $T_f(\cdot,y)$ is an optimal map, with cost $C(y)$;
(P3) if $f'\in\cF$ and $f'(\cdot,y)$ is also optimal in~\eqref{eq:dual},
then both maps induce the same optimal coupling $\gamma$, so $T_{f'}(\cdot,y)=T_f(\cdot,y)$ $\PX$-a.e.
 
\emph{Step 4 (existence and (i)--(iii)).} Set $T^*:=T_{f^*}$ and $\psi^*:=\psi_{f^*}$. By Step~1, equality holds in~\eqref{eq:pw} for
$(f^*,T^*)$ everywhere, so $T^*$ attains $\inf_TJ(f^*,T)$ by Appendix~\ref{app:lem}, Step~3, and $f^*$ attains the supremum by Lemma~\ref{lem:reduction}. Hence $(f^*,T^*)$ is a solution. Since $f^*(\cdot,y)$ is optimal for every $y$, (i) is (P1), and the claim for $\tilde\pi_k$ follows since $\tilde\pi_k=\Pc{\Delta Y_k}$ by Bayes' rule.
(ii) By (P2), integrating in y, $T^*$ realizes the update with cost $\E[C(Y)]$ in~\eqref{eq:monge}; since this is the lower bound of step~(1) in Section ~\ref{sec:ctm}, $T^*$ solves~\eqref{eq:monge}.
(iii) is Step~2 with $f=f^*$ on $\theta\in D_{f^*}^y$, a set of full $\PX$-measure; $\psi^*(\cdot,y)$ is Lipschitz by Step~1.
 
\emph{Step 5 (uniqueness).} Let $(f,T)$ be a solution. By Appendix~\ref{app:lem}, Steps~3 and~5, for $\PY$-a.e.\ $y$, $f(\cdot,y)$ is optimal in~\eqref{eq:dual}, and equality holds in~\eqref{eq:pw} for $\PX$-a.e.\ $\theta$ (restricted to sectional form through Fubini's theorem). For such $y$, Step~2 gives $T(\cdot,y)=T_f(\cdot,y)$ and (P3) gives $T_f(\cdot,y)=T_{f^*}(\cdot,y)=T^*(\cdot,y)$, both $\PX$-a.e. By Fubini's theorem, $T=T^*$ $\PX\otimes\PY$-a.e. \hfill$\blacksquare$

\bibliographystyle{IEEEtran}
\bibliography{references}

@article{jensen2007cross,
  title={Cross-frequency coupling between neuronal oscillations},
  author={Jensen, Ole and Colgin, Laura Lee},
  journal={Trends in Cognitive Sciences},
  volume={11},
  number={7},
  pages={267--269},
  year={2007},
  publisher={Elsevier},
  doi={10.1016/j.tics.2007.05.003}
}

@article{canolty2010functional,
  title={The functional role of cross-frequency coupling},
  author={Canolty, Ryan T. and Knight, Robert T.},
  journal={Trends in Cognitive Sciences},
  volume={14},
  number={11},
  pages={506--515},
  year={2010},
  publisher={Elsevier},
  doi={10.1016/j.tics.2010.09.001}
}

@inproceedings{taghvaei2022optimal,
  title={An optimal transport formulation of {B}ayes' law for nonlinear filtering algorithms},
  author={Taghvaei, Amirhossein and Hosseini, Bamdad},
  booktitle={2022 IEEE 61st Conference on Decision and Control (CDC)},
  pages={6608--6613},
  year={2022},
  organization={IEEE}
}

@inproceedings{aljarrah2024nonlinear,
  title={Nonlinear Filtering with {B}renier Optimal Transport Maps},
  author={Al-Jarrah, Mohammad and Jin, Niyizhen and Hosseini, Bamdad and Taghvaei, Amirhossein},
  booktitle={Proceedings of the 41st International Conference on Machine Learning},
  series={Proceedings of Machine Learning Research},
  volume={235},
  year={2024}
}

@article{grange2023computational,
  title={Computational Optimal Transport and Filtering on {R}iemannian Manifolds},
  author={Grange, Daniel and Al-Jarrah, Mohammad and Baptista, Ricardo and Taghvaei, Amirhossein and Georgiou, Tryphon T. and Phillips, Sean and Tannenbaum, Allen},
  journal={IEEE Control Systems Letters},
  year={2023},
  note={arXiv:2309.08847}
}

@article{mccann2001polar,
  title={Polar factorization of maps on {R}iemannian manifolds},
  author={McCann, Robert J.},
  journal={Geometric and Functional Analysis},
  volume={11},
  number={3},
  pages={589--608},
  year={2001}
}

@article{cordero1999transport,
  title={Sur le transport de mesures p{\'e}riodiques},
  author={Cordero-Erausquin, Dario},
  journal={Comptes Rendus de l'Acad{\'e}mie des Sciences, S{\'e}rie I, Math{\'e}matique},
  volume={329},
  pages={199--202},
  year={1999}
}

@book{villani2009optimal,
  title={Optimal Transport: Old and New},
  author={Villani, C{\'e}dric},
  series={Grundlehren der mathematischen Wissenschaften},
  volume={338},
  publisher={Springer},
  year={2009}
}

@book{aliprantis2006infinite,
  title={Infinite Dimensional Analysis: A Hitchhiker's Guide},
  author={Aliprantis, Charalambos D. and Border, Kim C.},
  edition={3},
  publisher={Springer},
  year={2006}
}

@article{tort2010measuring,
  title={Measuring phase-amplitude coupling between neuronal oscillations of different frequencies},
  author={Tort, Adriano B. L. and Komorowski, Robert and Eichenbaum, Howard and Kopell, Nancy},
  journal={Journal of Neurophysiology},
  volume={104},
  number={2},
  pages={1195--1210},
  year={2010}
}

@inproceedings{makkuva2020optimal,
  title={Optimal transport mapping via input convex neural networks},
  author={Makkuva, Ashok and Taghvaei, Amirhossein and Oh, Sewoong and Lee, Jason},
  booktitle={Proceedings of the 37th International Conference on Machine Learning},
  series={Proceedings of Machine Learning Research},
  volume={119},
  pages={6672--6681},
  year={2020}
}

@book{Jazwinski1970,
  author    = {Andrew H. Jazwinski},
  title     = {Stochastic Processes and Filtering Theory},
  publisher = {Academic Press},
  address   = {New York},
  year      = {1970}
}

@article{Evensen2003,
  author  = {Geir Evensen},
  title   = {The ensemble {K}alman filter: theoretical formulation and practical implementation},
  journal = {Ocean Dynamics},
  volume  = {53},
  number  = {4},
  pages   = {343--367},
  year    = {2003}
}

@article{Gordon1993,
  author  = {Neil J. Gordon and David J. Salmond and Adrian F. M. Smith},
  title   = {Novel approach to nonlinear/non-{G}aussian {B}ayesian state estimation},
  journal = {IEE Proceedings F (Radar and Signal Processing)},
  volume  = {140},
  number  = {2},
  pages   = {107--113},
  year    = {1993}
}

@article{Szekely2013,
  author  = {G{\'a}bor J. Sz{\'e}kely and Maria L. Rizzo},
  title   = {Energy statistics: a class of statistics based on distances},
  journal = {Journal of Statistical Planning and Inference},
  volume  = {143},
  number  = {8},
  pages   = {1249--1272},
  year    = {2013}
}

@article{buzsaki2013scaling,
  title={Scaling brain size, keeping timing: evolutionary preservation of brain rhythms},
  author={Buzs{\'a}ki, Gy{\"o}rgy and Logothetis, Nikos and Singer, Wolf},
  journal={Neuron},
  volume={80},
  number={3},
  pages={751--764},
  year={2013}
}

@article{buzsaki2023brain,
  title={Brain rhythms have come of age},
  author={Buzs{\'a}ki, Gy{\"o}rgy and V{\"o}r{\"o}slakos, Mih{\'a}ly},
  journal={Neuron},
  volume={111},
  number={7},
  pages={922--926},
  year={2023}
}

@article{kopell2014beyond,
  title={Beyond the connectome: the dynome},
  author={Kopell, Nancy J. and Gritton, Howard J. and Whittington, Miles A. and Kramer, Mark A.},
  journal={Neuron},
  volume={83},
  number={6},
  pages={1319--1328},
  year={2014}
}

@article{canolty2006high,
  title={High gamma power is phase-locked to theta oscillations in human neocortex},
  author={Canolty, Ryan T. and Edwards, Erik and Dalal, Sarang S. and Soltani, Maryam and Nagarajan, Srikantan S. and Kirsch, Heidi E. and Berger, Mitchel S. and Barbaro, Nicholas M. and Knight, Robert T.},
  journal={Science},
  volume={313},
  number={5793},
  pages={1626--1628},
  year={2006}
}

@article{lakatos2005oscillatory,
  title={An oscillatory hierarchy controlling neuronal excitability and stimulus processing in the auditory cortex},
  author={Lakatos, Peter and Shah, Ankoor S. and Knuth, Kevin H. and Ulbert, Istvan and Karmos, George and Schroeder, Charles E.},
  journal={Journal of Neurophysiology},
  volume={94},
  number={3},
  pages={1904--1911},
  year={2005}
}

@article{giraud2012cortical,
  title={Cortical oscillations and speech processing: emerging computational principles and operations},
  author={Giraud, Anne-Lise and Poeppel, David},
  journal={Nature Neuroscience},
  volume={15},
  number={4},
  pages={511--517},
  year={2012}
}

@article{gross2013speech,
  title={Speech rhythms and multiplexed oscillatory sensory coding in the human brain},
  author={Gross, Joachim and Hoogenboom, Nienke and Thut, Gregor and Schyns, Philippe and Panzeri, Stefano and Belin, Pascal and Garrod, Simon},
  journal={PLoS Biology},
  volume={11},
  number={12},
  pages={e1001752},
  year={2013}
}

@article{hyafil2015speech,
  title={Speech encoding by coupled cortical theta and gamma oscillations},
  author={Hyafil, Alexandre and Fontolan, Lorenzo and Kabdebon, Claire and Gutkin, Boris and Giraud, Anne-Lise},
  journal={eLife},
  volume={4},
  pages={e06213},
  year={2015}
}

@article{howe2017acetylcholine,
  author  = {Howe, William M. and Gritton, Howard J. and Lusk, Nicholas A. and Roberts, Elizabeth A. and Hetrick, Vaughn L. and Berke, Joshua D. and Sarter, Martin},
  title   = {Acetylcholine release in prefrontal cortex promotes gamma oscillations and theta-gamma coupling during cue detection},
  journal = {Journal of Neuroscience},
  volume  = {37},
  number  = {12},
  pages   = {3215--3230},
  year    = {2017}
}

@article{kramer2008sharp,
  title={Sharp edge artifacts and spurious coupling in {EEG} frequency comodulation measures},
  author={Kramer, Mark A. and Tort, Adriano B. L. and Kopell, Nancy J.},
  journal={Journal of Neuroscience Methods},
  volume={170},
  number={2},
  pages={352--357},
  year={2008}
}

@article{aru2015untangling,
  title={Untangling cross-frequency coupling in neuroscience},
  author={Aru, Juhan and Aru, Jaan and Priesemann, Viola and Wibral, Michael and Lana, Luiz and Pipa, Gordon and Singer, Wolf and Vicente, Raul},
  journal={Current Opinion in Neurobiology},
  volume={31},
  pages={51--61},
  year={2015},
  doi={10.1016/j.conb.2014.08.002}
}

@article{matsuda2017time,
  title={Time series decomposition into oscillation components and phase estimation},
  author={Matsuda, Takeru and Komaki, Fumiyasu},
  journal={Neural Computation},
  volume={29},
  number={2},
  pages={332--367},
  year={2017},
  doi={10.1162/NECO_a_00916}
}

@article{soulat2022state,
  title={State space methods for phase amplitude coupling analysis},
  author={Soulat, Hugo and Stephen, Emily P. and Beck, Amanda M. and Purdon, Patrick L.},
  journal={Scientific Reports},
  volume={12},
  pages={15940},
  year={2022},
  doi={10.1038/s41598-022-18475-3}
}

@inproceedings{tilton2013multi,
  title={Multi-dimensional feedback particle filter for coupled oscillators},
  author={Tilton, Adam K. and Mehta, Prashant G. and Meyn, Sean P.},
  booktitle={2013 American Control Conference (ACC)},
  address={Washington, DC, USA},
  pages={2415--2421},
  year={2013}
}

@article{yang2013feedback,
  title={Feedback particle filter},
  author={Yang, Tao and Mehta, Prashant G. and Meyn, Sean P.},
  journal={IEEE Transactions on Automatic Control},
  volume={58},
  number={10},
  pages={2465--2480},
  year={2013}
}

@article{snyder2008obstacles,
  title={Obstacles to high-dimensional particle filtering},
  author={Snyder, Chris and Bengtsson, Thomas and Bickel, Peter and Anderson, Jeff},
  journal={Monthly Weather Review},
  volume={136},
  number={12},
  pages={4629--4640},
  year={2008}
}

@article{elmoselhy2012bayesian,
  title={Bayesian inference with optimal maps},
  author={El Moselhy, Tarek A. and Marzouk, Youssef M.},
  journal={Journal of Computational Physics},
  volume={231},
  number={23},
  pages={7815--7850},
  year={2012}
}

@article{reich2013nonparametric,
  title={A nonparametric ensemble transform method for {B}ayesian inference},
  author={Reich, Sebastian},
  journal={SIAM Journal on Scientific Computing},
  volume={35},
  number={4},
  pages={A2013--A2024},
  year={2013}
}

@article{taghvaei2021optimal,
  title={Optimal transportation methods in nonlinear filtering},
  author={Taghvaei, Amirhossein and Mehta, Prashant G.},
  journal={IEEE Control Systems Magazine},
  volume={41},
  number={4},
  pages={34--49},
  year={2021}
}

@article{spantini2022coupling,
  title={Coupling techniques for nonlinear ensemble filtering},
  author={Spantini, Alessio and Baptista, Ricardo and Marzouk, Youssef},
  journal={SIAM Review},
  volume={64},
  number={4},
  pages={921--953},
  year={2022}
}

\end{document}